\documentclass[11pt]{amsart}

\usepackage[margin=1.1in]{geometry}
\usepackage{amsmath,amssymb,amsthm}
\usepackage{alltt}
\usepackage{booktabs}
\usepackage{array}
\usepackage[hidelinks]{hyperref}

\newtheorem{theorem}{Theorem}[section]
\newtheorem{lemma}[theorem]{Lemma}
\newtheorem{proposition}[theorem]{Proposition}
\newtheorem{corollary}[theorem]{Corollary}
\newtheorem{conjecture}[theorem]{Conjecture}
\theoremstyle{definition}
\newtheorem{definition}[theorem]{Definition}
\newtheorem{example}[theorem]{Example}
\theoremstyle{remark}
\newtheorem{remark}[theorem]{Remark}

\newcommand{\Z}{\mathbb{Z}}
\newcommand{\Q}{\mathbb{Q}}
\newcommand{\R}{\mathbb{R}}
\newcommand{\C}{\mathbb{C}}
\newcommand{\Zn}{\mathbb{Z}/n\mathbb{Z}}
\newcommand{\one}{\mathbf{1}}
\newcommand{\Lam}{\Lambda_n}
\newcommand{\trdeg}{\operatorname{trdeg}}
\newcommand{\topw}{\operatorname{top}}
\newcommand{\botw}{\operatorname{bot}}
\newcommand{\Nm}{\operatorname{N}}
\newcommand{\conj}[1]{\overline{#1}}
\newcommand{\DOI}[1]{doi:\href{https://doi.org/#1}{\nolinkurl{#1}}}

\title[Uniform mixing on cycles and Schanuel's conjecture]{Uniform mixing of continuous-time quantum walks on cycles and Schanuel's conjecture}

\author{Rohan Balani}
\address{Georgia Institute of Technology, Atlanta, GA, USA}
\email{rbalani6@gatech.edu}


\begin{document}

\begin{abstract}
A continuous-time quantum walk on a graph admits uniform mixing if, at some time, the walk started at a vertex is equally likely to be found at every vertex. Ahmadi, Belk, Tamon and Wendler conjectured that $C_3$ and $C_4$ are the only cycles with this property. We prove two results. First, for every even $n\ge 6$ and every time $t$, some vertex of $C_n$ has probability differing from $1/n$ by at least $1/n^2$. Hence no even cycle other than $C_4$ admits uniform or $\varepsilon$-uniform mixing; this settles the cycles $C_{4a^2}$ with $a\ge 2$, the only even cycles other than $C_4$ for which $\varepsilon$-uniform mixing had not been ruled out. The same bound holds for every bipartite circulant Hamiltonian with real weights. Second, we give an independent proof of a recent theorem of Ye: assuming Schanuel's conjecture, no cycle $C_n$ with $n\ge 5$ admits uniform mixing, so the conjecture of Ahmadi et al.\ follows from Schanuel's conjecture. For $n\ge 26$ our proof combines Schanuel's conjecture with a norm estimate in cyclotomic fields; the odd cycles with $5\le n\le 25$ are handled by explicit certificates that track extreme monomials of the polynomials involved. Both theorems are formalized in Lean~4 with Mathlib, with Schanuel's conjecture as an explicit hypothesis.
\end{abstract}

\maketitle

\section{Introduction}

Let $X$ be a graph with adjacency matrix $A$. The \emph{continuous-time quantum walk} on $X$ is the one-parameter unitary group $U(t)=e^{-itH}$, $t\in\R$, where $H$ is a real symmetric matrix supported on the edges of $X$; for the walk on $X$ itself one takes $H=A$ or, as below, $H=A/2$. Rescaling $H$ only rescales time, and for a $k$-regular graph the Laplacian walk satisfies $e^{-it(kI-A)}=e^{-itk}\,\conj{e^{-itA}}$, so it has the same probabilities as the adjacency walk; none of the properties below depend on these choices. If the walk starts at a vertex $v_0$, the probability of finding it at a vertex $v$ at time $t$ is $|U(t)_{vv_0}|^2$. The graph $X$ on $n$ vertices admits \emph{uniform mixing} (at $v_0$) if $|U(t)_{vv_0}|^2=1/n$ for all $v$ at some time $t>0$, and \emph{$\varepsilon$-uniform mixing} if for every $\varepsilon>0$ there is a time $t$ at which $\bigl||U(t)_{vv_0}|^2-1/n\bigr|<\varepsilon$ for all $v$. For vertex-transitive graphs, such as cycles, the starting vertex does not matter.

Moore and Russell showed that the walk on the hypercube admits uniform mixing \cite{MR02}. Ahmadi, Belk, Tamon and Wendler \cite{ABTW03} proved that among the balanced complete multipartite graphs only $K_2$, $K_3$, $K_4$ and $C_4=K_{2,2}$ admit uniform mixing, and conjectured \cite[Conjecture~1]{ABTW03} that $C_3$ and $C_4$ are the only cycles that admit uniform mixing. Adamczak et al.\ \cite{A+07} showed that the walk on most even cycles is never uniform. Godsil, Mullin and Roy \cite{GMR17} proved that uniform mixing does not occur on $C_{2m}$ for $m\ge3$ or on $C_p$ for primes $p\ge5$, and that $C_p$ admits $\varepsilon$-uniform mixing for every prime $p$. Cao and Zhu \cite{CZ26} proved that $C_9$ and $C_{15}$ do not admit uniform mixing and that $C_{p^2}$ admits $\varepsilon$-uniform mixing for every prime $p$; Gray, Patel and Young \cite{GPY26} gave an independent proof for $C_9$ using Gr\"obner bases, and a Lean proof that $C_{21}$ does not admit uniform mixing has been posted \cite{TR26}. For $\varepsilon$-uniform mixing, Monterde \cite[Theorem~9]{Mon26} proved that a weighted bipartite graph on $n$ vertices admitting $\varepsilon$-uniform mixing has $n\equiv0\pmod 4$, and that $n$ is an even perfect square if the graph is moreover singular and integer-weighted. Since the adjacency matrix of $C_n$ is singular exactly when $4\mid n$, the only even cycles other than $C_4$ for which $\varepsilon$-uniform mixing was not excluded are the cycles $C_{4a^2}$ with $a\ge2$.

\subsection*{Results}
Our first result concerns even cycles and needs no hypothesis. It applies to any \emph{bipartite circulant} Hamiltonian on $\Zn$, that is, a matrix $H=(c(j-k))_{j,k\in\Zn}$ with $c\colon\Zn\to\R$, $c(-s)=c(s)$, and $c(s)=0$ for every even $s$ (for even $n$ the parity of $s\in\Zn$ is well defined). The cycle $C_n$ with $H=A/2$ is the case $c(\pm1)=\tfrac12$ and $c(s)=0$ otherwise.

\begin{theorem}\label{thm:even}
Let $n\ge6$ be even and let $H$ be a bipartite circulant Hamiltonian on $\Zn$. For every $t\in\R$ there is a vertex $j\in\Zn$ with
\[
\Bigl|\,\bigl|(e^{-itH})_{j0}\bigr|^2-\frac1n\,\Bigr|\;\ge\;\frac1{n^2}.
\]
\end{theorem}

\begin{corollary}\label{cor:even}
For even $n\ge6$ the cycle $C_n$ admits neither uniform mixing nor $\varepsilon$-uniform mixing. In particular $C_4$ is the only even cycle that admits $\varepsilon$-uniform mixing.
\end{corollary}

The statement about uniform mixing is due to Godsil, Mullin and Roy \cite{GMR17}. By Monterde's theorem \cite[Theorem~9]{Mon26}, the statement about $\varepsilon$-uniform mixing was already known unless $n=4a^2$ with $a\ge2$; those cases and the explicit bound of Theorem~\ref{thm:even} are new. Our proof does not use these earlier results.

Our second result concerns all cycles and is conditional on Schanuel's conjecture.

\begin{conjecture}[Schanuel; see \cite{Lan66}]\label{conj:schanuel}
If $z_1,\dots,z_N\in\C$ are linearly independent over $\Q$, then the field $\Q(z_1,\dots,z_N,e^{z_1},\dots,e^{z_N})$ has transcendence degree at least $N$ over $\Q$.
\end{conjecture}

\begin{theorem}[Ye \cite{Ye26}]\label{thm:main}
Assume Schanuel's conjecture. Then no cycle $C_n$ with $n\ge5$ admits uniform mixing.
\end{theorem}

Thus the conjecture of Ahmadi, Belk, Tamon and Wendler follows from Schanuel's conjecture. Theorem~\ref{thm:main} was first proved, and formalized in Lean, by Ye \cite{Ye26}, whose manuscript and formalization were posted on 15 December 2026. The proof given here was found independently; we learned of \cite{Ye26} only after the first version of this paper had appeared. Both proofs reduce uniform mixing to a common factor of the autocorrelation polynomials, as in Section~\ref{sec:schanuel}, but they exclude this factor by different arguments: Ye uses an Ostrowski-type weight together with a theorem excluding $\Q$-proportional differences of eigenvalues of $C_n$ and an extremal argument in $\Zn$, while we use the cyclotomic norm estimate of Section~\ref{sec:large} for $n\ge26$ and the certificates of Section~\ref{sec:small} for $5\le n\le25$. Theorem~\ref{thm:even} and the statement about $\varepsilon$-uniform mixing in Corollary~\ref{cor:even} do not appear in \cite{Ye26}, which concerns exact uniform mixing. A few remarks are in order.

\begin{remark}\label{rem:intro}
(1) For even $n$, Theorem~\ref{thm:main} follows from Theorem~\ref{thm:even} and does not use Schanuel's conjecture. For odd $n$, unconditional proofs were previously known for prime $n\ge5$ \cite{GMR17}, for $n=9$ \cite{CZ26,GPY26} and for $n=15$ \cite{CZ26}, and in Lean for $n=21$ \cite{TR26}. Since the first version of this paper appeared, Aw, Cao and Ku \cite{ACK26} have proved that no cycle of prime-power order $n\ge5$ admits uniform mixing.

(2) For odd $n$, Theorem~\ref{thm:main} cannot be strengthened to $\varepsilon$-uniform mixing in general, since $C_p$ and $C_{p^2}$ admit $\varepsilon$-uniform mixing \cite{GMR17,CZ26}.

(3) A proof of Schanuel's conjecture has recently been announced \cite{OAI26}, together with a Lean formalization whose main theorem states Schanuel's conjecture in the same form as our hypothesis (see Section~\ref{sec:lean}). Sutherland \cite{Sut26} reports that the Lean proof in \cite{OAI26} passed independent machine checks; the report does not include a review of the human-readable argument. If that proof is confirmed, Theorem~\ref{thm:main} holds unconditionally and the conjecture of Ahmadi et al.\ is settled.
\end{remark}

\subsection*{Methods}
For even cycles the amplitudes of the walk have a rigid real-or-imaginary structure. Rounding them to signs produces a symmetric $\pm1$ sequence whose even autocorrelations all vanish, which is impossible for $n\ge6$ (Section~\ref{sec:even}).

For Theorem~\ref{thm:main}, let $\mu_k=\cos(2\pi k/n)$. The $\Z$-span of the $\mu_k$ is a lattice $\Lam$ of some rank $r$; writing the $\mu_k$ in a basis $\lambda_1,\dots,\lambda_r$, uniform mixing at time $t$ says that the point $u=(e^{-it\lambda_1},\dots,e^{-it\lambda_r})$ is a common zero of explicit polynomials $F_s$, $s\ne0$, with positive integer coefficients. Schanuel's conjecture makes $r-1$ coordinates of $u$ algebraically independent, which forces the $F_s$ to have a common factor $G$ with at least two monomials (Section~\ref{sec:schanuel}). We then rule out such a factor. The basic tool is elementary: for a monomial order given by a linear weight, the largest monomial of a product is the product of the largest monomials of the factors (Section~\ref{sec:extreme}). For $n\ge26$, weighting monomials by the Galois conjugates of $\lambda_1,\dots,\lambda_r$ shows that two monomials of $G$ differ by a nonzero lattice vector $v$ whose conjugates all have absolute value less than $1/2$. Then $2v$ is a nonzero algebraic integer whose norm has absolute value less than $1$, which is impossible (Section~\ref{sec:large}). For the eleven odd $n$ with $5\le n\le25$ this estimate is too weak, and we use instead explicit chains of integer weights that force $G$ to be a monomial (Section~\ref{sec:small}).

\subsection*{Formalization}
Theorems~\ref{thm:even} and~\ref{thm:main} are formalized in Lean~4 \cite{dMU21} with Mathlib \cite{Mathlib20}; see Section~\ref{sec:lean}. The definitions of the walk on $C_n$ and of uniform mixing are taken verbatim from the Formal Conjectures repository \cite{FC}, where the conjecture of Ahmadi et al.\ is stated as \texttt{cycle\_mixing}. Our Lean statement of Theorem~\ref{thm:main} is exactly that statement with Schanuel's conjecture as a hypothesis, and the hypothesis has the same form as the statements of Schanuel's conjecture in \cite{FC} and \cite{OAI26}. The proofs use only Lean's standard axioms.

\section{Setup}\label{sec:setup}

Throughout, $n\ge3$, indices are taken modulo $n$, and $\zeta=e^{2\pi i/n}$. Let $c\colon\Zn\to\R$ satisfy $c(-s)=c(s)$ and let $H=(c(j-k))_{j,k}$. The vectors $(\zeta^{jk})_{j\in\Zn}$, $k\in\Zn$, are eigenvectors of $H$ with real eigenvalues
\[
\mu_k=\sum_{s\in\Zn}c(s)\,\zeta^{-sk},\qquad \mu_{-k}=\mu_k .
\]
For the cycle, $H=A/2$ and $\mu_k=\cos(2\pi k/n)$. Fix $t\in\R$ and put
\begin{equation}\label{eq:zhat}
z_k=e^{-it\mu_k},\qquad \hat z_j=\sum_{k\in\Zn}\zeta^{jk}z_k .
\end{equation}
Diagonalizing $H$ gives $(e^{-itH})_{j0}=\hat z_j/n$, so the probability of vertex $j$ is
\begin{equation}\label{eq:prob}
P_j(t)=\frac{|\hat z_j|^2}{n^2}.
\end{equation}
In particular, uniform mixing at time $t$ means $|\hat z_j|^2=n$ for all $j$. Since $|z_k|=1$, the orthogonality of characters gives, for all $l,s\in\Zn$,
\begin{align}
\sum_{j}\hat z_{j+l}\,\conj{\hat z_j}&=n\sum_k|z_k|^2\zeta^{lk}=n^2\,[\,l=0\,],\label{eq:parseval}\\
\sum_j|\hat z_j|^2\zeta^{-js}&=n\sum_k z_{k+s}\,\conj{z_k}.\label{eq:autocorr}
\end{align}

\section{Even cycles}\label{sec:even}

In this section $n=2m$ with $m\ge3$, and $c$ vanishes on even residues. Then $\zeta^{-s(k+m)}=-\zeta^{-sk}$ for odd $s$, so
\[
\mu_{k+m}=-\mu_k,\qquad z_{k+m}=\conj{z_k},\qquad z_{-k}=z_k .
\]

\begin{lemma}\label{lem:realimag}
For all $j$, $\conj{\hat z_j}=(-1)^j\hat z_j$ and $\hat z_{-j}=\hat z_j$. Hence there are real numbers $r_j$ with $r_{-j}=r_j$, $\hat z_j=r_j$ for even $j$ and $\hat z_j=i\,r_j$ for odd $j$, and
\begin{equation}\label{eq:rorth}
\sum_{j\in\Zn} r_{j+l}\,r_j=0\qquad\text{for every even } l\not\equiv0 .
\end{equation}
\end{lemma}

\begin{proof}
Substituting $k\mapsto-k$ and using $z_{-k}=z_k$ gives $\hat z_{-j}=\hat z_j$. Using $z_{k+m}=\conj{z_k}$, then $k\mapsto k-m$ and $\zeta^{m}=-1$,
\[
\conj{\hat z_j}=\sum_k\zeta^{-jk}z_{k+m}=\sum_k\zeta^{-j(k-m)}z_k=(-1)^j\sum_k\zeta^{-jk}z_k=(-1)^j\hat z_{-j}=(-1)^j\hat z_j .
\]
This gives the $r_j$. For even $l$, the indices $j$ and $j+l$ have the same parity, so $\hat z_{j+l}\conj{\hat z_j}=r_{j+l}r_j$ in both cases, and \eqref{eq:rorth} is \eqref{eq:parseval}.
\end{proof}

For $\sigma\colon\Zn\to\{\pm1\}$ write $A_\sigma(l)=\sum_{j}\sigma(j+l)\sigma(j)$.

\begin{lemma}\label{lem:signs}
Let $n=2m\ge6$ and let $\sigma\colon\Zn\to\{\pm1\}$ satisfy $\sigma(-j)=\sigma(j)$. Then $A_\sigma(l)\ne0$ for some even $l\not\equiv0$.
\end{lemma}

\begin{proof}
Write $\sigma=1-2\beta$ with $\beta\colon\Zn\to\{0,1\}$ and $B=\sum_j \beta(j)$. Expanding,
\begin{equation}\label{eq:mod4}
A_\sigma(l)=n-4B+4\sum_j \beta(j+l)\beta(j)\equiv n\pmod 4 .
\end{equation}
If $n\equiv2\pmod4$, then $A_\sigma(2)\equiv2\pmod 4$, so $A_\sigma(2)\ne0$.

Let $4\mid n$ and suppose $A_\sigma(l)=0$ for all even $l\not\equiv0$. Let $e\in\Zn\setminus\{0,m\}$, so that $2e\not\equiv0$. By symmetry of $\beta$,
\[
0=A_\sigma(-2e)=n-4B+4\sum_j \beta(2e-j)\beta(j).
\]
The involution $j\mapsto 2e-j$ of $\Zn$ fixes exactly $j=e$ and $j=e+m$ (note $e-m\equiv e+m$), so $\sum_j \beta(2e-j)\beta(j)=\beta(e)+\beta(e+m)+2Q$ for an integer $Q$. Dividing by $4$ gives $\beta(e)+\beta(e+m)\equiv B-n/4\pmod 2$. Hence $\sigma(e)\sigma(e+m)=(-1)^{\beta(e)+\beta(e+m)}$ equals the same sign $\eta$ for all $e\notin\{0,m\}$. Since $m$ is even and nonzero,
\[
0=A_\sigma(m)=2\sigma(0)\sigma(m)+(n-2)\eta ,
\]
so $n-2\le2$, contradicting $n\ge8$ (recall that $4\mid n$ and $n\ge6$).
\end{proof}

\begin{proof}[Proof of Theorem~\ref{thm:even}]
Suppose that at some time $t$ every vertex satisfies $|P_j(t)-1/n|<1/n^2$. By \eqref{eq:prob}, $|r_j^2-n|<1$ for all $j$; in particular $r_j\ne0$. Let $\sigma(j)$ be the sign of $r_j$; then $\sigma(-j)=\sigma(j)$. For all $j,l$ the numbers $r_{j+l}^2$ and $r_j^2$ lie in $(n-1,n+1)$, hence so does their geometric mean $|r_{j+l}r_j|$, and therefore $|r_{j+l}r_j-n\,\sigma(j+l)\sigma(j)|<1$. Summing over $j$ and using \eqref{eq:rorth}, for every even $l\not\equiv0$,
\[
n\,|A_\sigma(l)|=\Bigl|\sum_j\bigl(r_{j+l}r_j-n\,\sigma(j+l)\sigma(j)\bigr)\Bigr|<n ,
\]
so $A_\sigma(l)=0$. This contradicts Lemma~\ref{lem:signs}.
\end{proof}

\begin{proof}[Proof of Corollary~\ref{cor:even}]
Both properties would produce, for $\varepsilon=1/n^2$, a time at which every vertex has probability within $1/n^2$ of $1/n$. The last sentence uses that $C_4$ admits uniform mixing \cite{ABTW03}.
\end{proof}

\section{From uniform mixing to a common factor}\label{sec:schanuel}

From now on $H=A/2$ is the walk on $C_n$, so $\mu_k=\cos(2\pi k/n)$ and $z_k=e^{-it\mu_k}$.

\subsection{The lattice and the polynomials}
Let $\Lam\subset\R$ be the additive group generated by $\mu_0,\dots,\mu_{n-1}$. It is a finitely generated torsion-free abelian group, hence free of some finite rank $r$. (In fact $r=\varphi(n)/2$, but we never use the value of $r$.) Fix a $\Z$-basis $\lambda_1,\dots,\lambda_r$ of $\Lam$ and write
\[
\mu_k=\sum_{i=1}^r b_{k,i}\,\lambda_i,\qquad b_k=(b_{k,1},\dots,b_{k,r})\in\Z^r .
\]
The $\lambda_i$ are linearly independent over $\Q$, and they lie in the real cyclotomic field $K_n^+=\Q(\zeta)\cap\R$, so they are algebraic. Choose an integer $M\ge0$ with $M\ge|b_{k,i}|+|b_{k',i}|$ for all $k,k',i$, put $\one=(1,\dots,1)$, and for $s\in\Zn$ define
\[
e^{(s)}_k=b_{k+s}-b_k+M\one\in\Z_{\ge0}^r,\qquad F_s=\sum_{k\in\Zn}x^{e^{(s)}_k}\in\Z[x_1,\dots,x_r].
\]
Each $F_s$ is nonzero, since its coefficients are positive integers.

\begin{lemma}\label{lem:Fs}
Let $u=(e^{-it\lambda_1},\dots,e^{-it\lambda_r})$. Then $F_s(u)=u^{M\one}\sum_k z_{k+s}\conj{z_k}$. In particular, if $C_n$ admits uniform mixing at time $t$, then $F_s(u)=0$ for every $s\not\equiv0$.
\end{lemma}

\begin{proof}
We have $z_k=e^{-it\mu_k}=u^{b_k}$ and $|u_i|=1$, so $z_{k+s}\conj{z_k}=u^{b_{k+s}-b_k}$, which gives the identity. Under uniform mixing $|\hat z_j|^2=n$ for all $j$, so the left side of \eqref{eq:autocorr} is $n\sum_j\zeta^{-js}=0$ for $s\not\equiv0$.
\end{proof}

\subsection{Schanuel's conjecture}

\begin{lemma}\label{lem:schanuel}
Assume Schanuel's conjecture and let $t\ne0$. Then $\trdeg_\Q\Q(u)\ge r-1$; that is, some $r-1$ of the coordinates of $u$ are algebraically independent over $\Q$.
\end{lemma}

\begin{proof}
The numbers $w_i=-it\lambda_i$ are linearly independent over $\Q$, and $e^{w_i}=u_i$. By Schanuel's conjecture the field $L=\Q(w_1,\dots,w_r,u_1,\dots,u_r)$ has transcendence degree at least $r$. Each $w_i$ is algebraic over $\Q(it)$ because $\lambda_i$ is algebraic, so $\trdeg L\le\trdeg\Q(it,u)\le 1+\trdeg\Q(u)$. A transcendence basis of $\Q(u)$ over $\Q$ can be chosen among the $u_i$.
\end{proof}

\begin{lemma}\label{lem:commonfactor}
Let $u\in(\C^\times)^r$ with $\trdeg_\Q\Q(u)\ge r-1$, and let $\mathcal F\subset\Q[x_1,\dots,x_r]$ be a set of polynomials vanishing at $u$ that contains a nonzero polynomial. Then there is $G\in\Q[x_1,\dots,x_r]$ with at least two monomials that divides every element of $\mathcal F$.
\end{lemma}

\begin{proof}
Let $\mathfrak p=\{f\in\Q[x]: f(u)=0\}$, a prime ideal. Since $\Q[x]/\mathfrak p\cong\Q[u]$, its Krull dimension is $\trdeg_\Q\Q(u)$. As $\mathfrak p\ne0$, this is at most $r-1$, hence equal to $r-1$, and so $\mathfrak p$ has height one. In the factorial ring $\Q[x]$ every prime of height one is principal: $\mathfrak p=(G)$ with $G$ irreducible, and $G$ divides every element of $\mathcal F$. Since no coordinate of $u$ is zero, no nonzero monomial vanishes at $u$, so $G$ is not a scalar multiple of a monomial.
\end{proof}

\begin{proposition}\label{prop:G}
Assume Schanuel's conjecture. If $C_n$ $(n\ge3)$ admits uniform mixing at a time $t>0$, then there is $G\in\Q[x_1,\dots,x_r]$ with at least two monomials that divides $F_s$ for every $s\not\equiv0$.
\end{proposition}

\begin{proof}
Combine Lemmas~\ref{lem:Fs}, \ref{lem:schanuel} and \ref{lem:commonfactor}, with $\mathcal F=\{F_s:s\not\equiv0\}$.
\end{proof}

\section{Extreme monomials}\label{sec:extreme}

Let $\Gamma$ be a linearly ordered abelian group. A \emph{weight} is an injective additive map $W\colon\Z^r\to\Gamma$. For a nonzero $f\in\Q[x_1,\dots,x_r]$ let $\topw_W(f)$ be the exponent in the support of $f$ with the largest value of $W$; it is unique because $W$ is injective. Note that $-W$ is again a weight, and write $\botw_W(f)=\topw_{-W}(f)$.

\begin{lemma}\label{lem:top}
For nonzero $g,h$, $\topw_W(gh)=\topw_W(g)+\topw_W(h)$, and $W(e)\le W(\topw_W g)+W(\topw_W h)$ for every exponent $e$ of $gh$.
\end{lemma}

\begin{proof}
Every exponent of $gh$ has the form $a+b$ with $a$ an exponent of $g$ and $b$ one of $h$, which gives the inequality. If $a+b=\topw_W g+\topw_W h$ with such $a,b$, then $W(a)+W(b)=W(\topw_W g)+W(\topw_W h)$ forces $W(a)=W(\topw_W g)$ and $W(b)=W(\topw_W h)$, hence $a=\topw_W g$ and $b=\topw_W h$. So the coefficient of $x^{\topw_W g+\topw_W h}$ in $gh$ is the product of two nonzero coefficients.
\end{proof}

\begin{corollary}[Width]\label{cor:width}
If $g\mid f\ne0$, then $W(\topw_W g)-W(\botw_W g)\le W(\topw_W f)-W(\botw_W f)$. In particular $|W(p)-W(q)|\le W(\topw_W f)-W(\botw_W f)$ for any two exponents $p,q$ of $g$.
\end{corollary}

\begin{proof}
Write $f=gh$ and apply Lemma~\ref{lem:top} to $W$ and to $-W$.
\end{proof}

\begin{lemma}[Top transfer]\label{lem:transfer}
Let $g\mid f\ne0$ and let $W,W'$ be weights with $\topw_W f=\topw_{W'}f$. Then $\topw_W g=\topw_{W'}g$.
\end{lemma}

\begin{proof}
Write $f=gh$. By Lemma~\ref{lem:top}, $\topw_W g+\topw_W h=\topw_{W'}g+\topw_{W'}h$. Applying $W$ gives
\[
W(\topw_W g)+W(\topw_W h)=W(\topw_{W'}g)+W(\topw_{W'}h),
\]
where $W(\topw_{W'}g)\le W(\topw_W g)$ and $W(\topw_{W'}h)\le W(\topw_W h)$. Hence both are equalities, and injectivity gives $\topw_{W'}g=\topw_W g$.
\end{proof}

\begin{corollary}[Chains]\label{cor:chain}
Let $g\ne0$. Suppose there are weights $W_0,W_1,\dots,W_N$ with $W_N=-W_0$ and, for each $0\le j<N$, a nonzero polynomial $f_j$ divisible by $g$ with $\topw_{W_j}f_j=\topw_{W_{j+1}}f_j$. Then $g$ is a scalar multiple of a monomial.
\end{corollary}

\begin{proof}
By Lemma~\ref{lem:transfer}, $\topw_{W_0}g=\topw_{W_N}g=\botw_{W_0}g$, so every exponent of $g$ has the same $W_0$-value; by injectivity $g$ has a single exponent.
\end{proof}

\section{Cycles of length at least 26}\label{sec:large}

For $a\in(\Zn)^\times$ let $\tau_a$ be the automorphism of $\Q(\zeta)$ with $\tau_a(\zeta)=\zeta^a$. It maps $K_n^+$ into itself; let $\sigma_a\colon K_n^+\to\R$ be its restriction. Then $\sigma_a(\mu_k)=\mu_{ak}$, and the map $e\mapsto\sigma_a\bigl(\sum_i e_i\lambda_i\bigr)$ is a weight $\Z^r\to\R$, because the $\lambda_i$ are linearly independent over $\Q$ and $\sigma_a$ is injective.

\begin{lemma}\label{lem:sigmawidth}
Let $a\in(\Zn)^\times$, let $s\in\Zn$ with $as\equiv1$, and let $W_a(e)=\sigma_a(\sum_i e_i\lambda_i)$. Then $W_a(\topw_{W_a}F_s)-W_a(\botw_{W_a}F_s)\le4\sin(\pi/n)$.
\end{lemma}

\begin{proof}
The exponents of $F_s$ are the $e^{(s)}_k$, and $W_a(e^{(s)}_k)=\sigma_a(\mu_{k+s}-\mu_k)+W_a(M\one)$. Since $a(k+s)\equiv ak+1$,
\[
\sigma_a(\mu_{k+s}-\mu_k)=\cos\frac{2\pi(ak+1)}{n}-\cos\frac{2\pi ak}{n}=-2\sin\frac{\pi(2ak+1)}{n}\,\sin\frac{\pi}{n}\in\Bigl[-2\sin\frac\pi n,\,2\sin\frac\pi n\Bigr].\qedhere
\]
\end{proof}

\begin{proof}[Proof of Theorem~\ref{thm:main} for $n\ge26$]
Suppose $C_n$ admits uniform mixing at a time $t>0$, and let $G$ be as in Proposition~\ref{prop:G}, with two distinct exponents $p\ne q$. Put $v=\sum_i(p_i-q_i)\lambda_i\in\Lam$; then $v\ne0$. For each $a\in(\Zn)^\times$, Corollary~\ref{cor:width} applied to $G\mid F_s$ with $s\equiv a^{-1}$, together with Lemma~\ref{lem:sigmawidth}, gives
\[
|\sigma_a(v)|=|W_a(p)-W_a(q)|\le4\sin(\pi/n).
\]
Now $2\mu_k=\zeta^k+\zeta^{-k}$, so $2v$ is a nonzero element of $\Z[\zeta]$, and its norm
\[
\Nm_{\Q(\zeta)/\Q}(2v)=\prod_{a\in(\Zn)^\times}\tau_a(2v)
\]
is a nonzero integer. On the other hand $\tau_a(2v)=\sigma_a(2v)$, so
\[
1\le\bigl|\Nm_{\Q(\zeta)/\Q}(2v)\bigr|=\prod_{a\in(\Zn)^\times}|\sigma_a(2v)|\le\bigl(8\sin(\pi/n)\bigr)^{\varphi(n)}.
\]
Since $8\sin(\pi/n)\le8\pi/n<1$ for $n\ge26$, this is a contradiction.
\end{proof}

\begin{remark}
The argument does not use the parity of $n$. Numerically $8\sin(\pi/n)<1$ exactly when $n\ge26$, so this estimate gives no contradiction for $n\le25$.
\end{remark}

\section{Odd cycles of length at most 25}\label{sec:small}

Let $n$ be odd with $5\le n\le25$ and $d=\varphi(n)$. We rule out the factor $G$ of Proposition~\ref{prop:G} with Corollary~\ref{cor:chain}, using weights that can be evaluated exactly on the exponents of the $F_s$.

\subsection{Weights from power-basis coordinates}
The ring $\Z[\zeta]$ has $\Z$-basis $1,\zeta,\dots,\zeta^{d-1}$; for $y\in\Z[\zeta]$ let $[y]\in\Z^d$ be its coordinate vector. For $v\in\Lam$ we have $2v\in\Z[\zeta]$, and for $w\in\Z^d$ we put $\phi_w(v)=\langle w,[2v]\rangle\in\Z$. Order $\R\times\R$ lexicographically and define
\[
W_{w,\pm}(e)=\Bigl(\phi_w\bigl(\textstyle\sum_i e_i\lambda_i\bigr),\ \pm\sum_i e_i\lambda_i\Bigr)\in\R\times\R .
\]
These are weights: they are additive, and injective because of the second coordinate. Moreover $W_{-w,-}=-W_{w,+}$. Let $T_k=[\zeta^k+\zeta^{-k}]=[2\mu_k]\in\Z^d$, and for $s,k\in\Zn$ put
\[
\delta_w(s,k)=\langle w,\,T_{k+s}-T_k\rangle .
\]
The first coordinate of $W_{w,\pm}(e^{(s)}_k)$ is $\phi_w(M\sum_i\lambda_i)+\delta_w(s,k)$. The vectors $T_k$ are computed by reducing $\zeta^m$, $0\le m<n$, modulo the cyclotomic polynomial $\Phi_n$.

\begin{definition}
Let $w\in\Z^d$ and $s\in\Zn$. An index $k^*\in\Zn$ is a \emph{strict top} for $(w,s)$ if $\delta_w(s,k)<\delta_w(s,k^*)$ for all $k\ne k^*$.
\end{definition}

\begin{lemma}\label{lem:stricttop}
If $k^*$ is a strict top for $(w,s)$, then $\topw_{W_{w,+}}F_s=\topw_{W_{w,-}}F_s=e^{(s)}_{k^*}$.
\end{lemma}

\begin{proof}
For every exponent $e^{(s)}_k\ne e^{(s)}_{k^*}$ of $F_s$, the first coordinate of $W_{w,\pm}$ at $e^{(s)}_k$ is strictly smaller than at $e^{(s)}_{k^*}$.
\end{proof}

\begin{definition}
A \emph{certificate} for $n$ consists of vectors $w^{(0)},\dots,w^{(N)}\in\Z^d$ with $w^{(N)}=-w^{(0)}$, and pairs $(s_j,k_j)\in\Zn\times\Zn$, $0\le j<N$, with $s_j\not\equiv0$, such that $k_j$ is a strict top both for $(w^{(j)},s_j)$ and for $(w^{(j+1)},s_j)$.
\end{definition}

\begin{proposition}\label{prop:certificate}
Assume Schanuel's conjecture. If there is a certificate for $n$, then $C_n$ does not admit uniform mixing.
\end{proposition}

\begin{proof}
Suppose $C_n$ admits uniform mixing at a time $t>0$, and let $G$ be as in Proposition~\ref{prop:G}. Put $W_j=W_{w^{(j)},+}$ for $j<N$ and $W_N=W_{w^{(N)},-}=W_{-w^{(0)},-}=-W_0$. By Lemma~\ref{lem:stricttop}, $\topw_{W_j}F_{s_j}=e^{(s_j)}_{k_j}=\topw_{W_{j+1}}F_{s_j}$ for every $j<N$, and $G\mid F_{s_j}$. By Corollary~\ref{cor:chain}, $G$ is a scalar multiple of a monomial, a contradiction.
\end{proof}

Checking a certificate is a finite computation with integers. Note that the vectors $T_k$, and hence the certificates, do not depend on the choice of the basis $\lambda_1,\dots,\lambda_r$.

\begin{example}[$n=5$]\label{ex:n5}
Here $d=4$ and $\zeta^4=-1-\zeta-\zeta^2-\zeta^3$, so
\[
T_0=(2,0,0,0),\qquad T_1=T_4=(-1,0,-1,-1),\qquad T_2=T_3=(0,0,1,1).
\]
Writing $e_0,\dots,e_3$ for the standard basis of $\Z^4$, a certificate is given by
\[
w^{(0)}=e_0,\quad w^{(1)}=e_0+e_3,\quad w^{(2)}=e_3,\quad w^{(3)}=-e_0+e_2+e_3,\quad w^{(4)}=-e_0,
\]
with $(s_j,k_j)=(1,4),(2,1),(1,1),(2,0)$. The values $\delta_w(s,k)$ for $k=0,\dots,4$ are:
\begin{center}
\begin{tabular}{cccl}
\toprule
$j$ & $s_j$ & $w$ & $(\delta_w(s_j,0),\dots,\delta_w(s_j,4))$\\
\midrule
0 & 1 & $w^{(0)}$ & $(-3,\,1,\,0,\,-1,\,\mathbf{3})$\\
  &   & $w^{(1)}$ & $(-4,\,3,\,0,\,-3,\,\mathbf{4})$\\
1 & 2 & $w^{(1)}$ & $(-1,\,\mathbf{3},\,-3,\,1,\,0)$\\
  &   & $w^{(2)}$ & $(1,\,\mathbf{2},\,-2,\,-1,\,0)$\\
2 & 1 & $w^{(2)}$ & $(-1,\,\mathbf{2},\,0,\,-2,\,1)$\\
  &   & $w^{(3)}$ & $(1,\,\mathbf{3},\,0,\,-3,\,-1)$\\
3 & 2 & $w^{(3)}$ & $(\mathbf{4},\,3,\,-3,\,-4,\,0)$\\
  &   & $w^{(4)}$ & $(\mathbf{2},\,-1,\,1,\,-2,\,0)$\\
\bottomrule
\end{tabular}
\end{center}
In each row the entry at $k=k_j$ (in bold) is the strict maximum.
\end{example}

\begin{proposition}\label{prop:tables}
For every odd $n$ with $5\le n\le25$ there is a certificate. Table~\ref{tab:certs} lists the pairs $(s_j,k_j)$ and Appendix~\ref{app:weights} lists the vectors $w^{(j)}$.
\end{proposition}

\begin{table}[ht]
\centering
\caption{Certificates for the odd $n$ with $5\le n\le25$: $d=\varphi(n)$, the number $N$ of steps, and the pairs $(s_j,k_j)$, $j=0,\dots,N-1$. The weight vectors are listed in Appendix~\ref{app:weights}.}
\label{tab:certs}
\begin{tabular}{cccl}
\toprule
$n$ & $d$ & $N$ & $(s_0,k_0),\dots,(s_{N-1},k_{N-1})$\\
\midrule
5 & 4 & 4 & $(1,4)$, $(2,1)$, $(1,1)$, $(2,0)$ \\
7 & 6 & 3 & $(1,0)$, $(3,0)$, $(2,1)$ \\
9 & 6 & 3 & $(2,5)$, $(3,6)$, $(4,1)$ \\
11 & 10 & 2 & $(2,7)$, $(4,1)$ \\
13 & 12 & 2 & $(4,10)$, $(6,7)$ \\
15 & 8 & 3 & $(5,8)$, $(1,12)$, $(4,3)$ \\
17 & 16 & 2 & $(8,8)$, $(2,4)$ \\
19 & 18 & 2 & $(8,11)$, $(3,1)$ \\
21 & 12 & 2 & $(2,0)$, $(9,13)$ \\
23 & 22 & 2 & $(2,10)$, $(5,19)$ \\
25 & 20 & 2 & $(6,23)$, $(8,1)$ \\
\bottomrule
\end{tabular}
\end{table}

The certificates were found by a computer search over sparse weight vectors with entries in $\{-1,0,1\}$. They are verified by Lean's kernel (Section~\ref{sec:lean}), and they can also be checked with a few lines of code from the data in Appendix~\ref{app:weights}. As an independent check by a different method, an exact computation with the computer algebra library FLINT shows that $\gcd(F_1,F_2)$ is a monomial for every odd $n$ with $5\le n\le25$, which by Proposition~\ref{prop:G} also rules out uniform mixing under Schanuel's conjecture.

\begin{proof}[Proof of Theorem~\ref{thm:main}]
For even $n\ge6$ this is Corollary~\ref{cor:even}. For odd $n\ge27$ it was proved in Section~\ref{sec:large}, and for odd $n$ with $5\le n\le25$ it follows from Propositions~\ref{prop:certificate} and~\ref{prop:tables}.
\end{proof}

\section{Formalization}\label{sec:lean}

Theorems~\ref{thm:even} and~\ref{thm:main}, and the first sentence of Corollary~\ref{cor:even}, are formalized in Lean~4 (version 4.36.0) with Mathlib (tag \texttt{v4.36.0}, commit \texttt{fc4f59e}), in about 3{,}000 lines. The code is available at \url{https://github.com/rohanbalani/quantum-walk-mixing}.

\subsection*{Statements}
The definitions of the Hamiltonian $A/2$ of $C_n$, of the transition matrix $e^{-itA/2}$, and of uniform mixing are copied verbatim from the file \texttt{CycleMixing.lean} of the Formal Conjectures repository \cite{FC}, where the conjecture of Ahmadi et al.\ is the statement \texttt{cycle\_mixing}. The main theorem reads:
\begin{alltt}\small
def SchanuelConjecture : Prop :=
  \(\forall\) (n : \(\mathbb{N}\)) (z : Fin n \(\to\) \(\mathbb{C}\)), LinearIndependent \(\mathbb{Q}\) z \(\to\)
    n \(\le\) Algebra.trdeg \(\mathbb{Q}\)
      (IntermediateField.adjoin \(\mathbb{Q}\) (Set.range z \(\cup\) Set.range (Complex.exp \(\circ\) z)))

theorem cycle_mixing_of_schanuel (hS : SchanuelConjecture) (n : \(\mathbb{N}\)) (hn : 5 \(\le\) n) :
    \(\neg\) \(\exists\) t : \(\mathbb{R}\), 0 < t \(\wedge\) IsUniform (fun j => transition n t j \(\langle\)0, by omega\(\rangle\))
\end{alltt}
Both declarations are in the namespace \texttt{AllCycles}. The theorem is \texttt{cycle\_mixing} of \cite{FC} with the additional hypothesis \texttt{hS}. The hypothesis has the same form as the statement of Schanuel's conjecture in \cite{FC} and as the theorem \path{OAI.NumberTheory.Transcendence.schanuel} of \cite{OAI26}. We have not compiled the two developments together, since \cite{OAI26} uses Lean~4.34.1 and an older version of Mathlib. Ye \cite{Ye26} gives an independent Lean formalization of Theorem~\ref{thm:main}, with the hypothesis in the same form. Theorem~\ref{thm:even} is \path{EvenCycleMixing.bipartite_circulant_deviation} and \path{EvenCycleMixing.even_cycle_deviation}, and the first sentence of Corollary~\ref{cor:even} is \path{EvenCycleMixing.even_cycle_no_uniform_mixing} and \path{EvenCycleMixing.even_cycle_not_eps_uniform}.

\subsection*{Proofs}
The formal proofs follow the paper, with two differences in presentation. The common factor of Lemma~\ref{lem:commonfactor} is constructed from the minimal polynomial of one coordinate of $u$ over the field generated by the others, using Gauss's lemma, rather than from heights of prime ideals. The certificates of Section~\ref{sec:small} are checked by evaluating the defining inequalities in Lean's kernel (\texttt{decide +kernel}); the power-basis coordinates $T_k$ are proved from the relations $\sum_{j<p}\zeta^{k+jn/p}=0$ for primes $p\mid n$. Every theorem depends only on the axioms \texttt{propext}, \texttt{Classical.choice} and \texttt{Quot.sound}; no \texttt{sorry} and no native code evaluation are used. With a prebuilt Mathlib, the project compiles in about a minute. The repository also contains the scripts that generate the certificates and perform the FLINT cross-check.

\section{Concluding remarks}\label{sec:remarks}

\begin{enumerate}
\item By Corollary~\ref{cor:even}, the question of which cycles admit $\varepsilon$-uniform mixing is now open only for odd $n$. The cycles $C_p$ and $C_{p^2}$ admit it \cite{GMR17,CZ26}; Cao and Zhu note that their construction fails for $C_{p^m}$ with $m\ge3$ and single out $C_{27}$ \cite{CZ26}. One checks the following: since $\lambda_1,\dots,\lambda_r$ are linearly independent over $\Q$, Kronecker's theorem shows that the points $u$ of Lemma~\ref{lem:Fs}, $t\in\R$, are dense in the torus $|x_1|=\dots=|x_r|=1$; together with \eqref{eq:autocorr} and the compactness of the torus, this shows that $C_n$ admits $\varepsilon$-uniform mixing exactly when the polynomials $F_s$, $s\not\equiv0$, have a common zero on that torus.
\item Mullin's conjecture (see \cite[Conjecture~6.1]{CZ26}) asserts that if a graph admits uniform mixing at time $t$, then $e^{it}$ is a root of unity. The method of Section~\ref{sec:schanuel} may be useful for conditional versions of this and of related questions for other circulant graphs.
\item Without Schanuel's conjecture, uniform mixing has been excluded on $C_n$ for every even $n\ge6$ and every prime $n\ge5$ \cite{GMR17}, every prime power $n\ge5$ \cite{ACK26}, $n=15$ \cite{CZ26} and, in Lean, $n=21$ \cite{TR26}. The smallest open case is $n=33$.
\end{enumerate}

\section*{Acknowledgments and use of AI}
The author thanks the contributors to the Formal Conjectures repository and to Mathlib, on which the formalization builds.

The results, proofs and Lean formalization in this paper were developed with extensive assistance from the AI system Claude (Anthropic), working under the author's direction; the AI system also drafted the manuscript. Every theorem is checked by the Lean kernel as described in Section~\ref{sec:lean}, with Schanuel's conjecture as an explicit hypothesis. The author has reviewed the manuscript and takes full responsibility for its content.

\appendix
\section{Certificate weights}\label{app:weights}

For each odd $n$ with $5\le n\le25$ we list the vectors $w^{(0)},\dots,w^{(N-1)}$ of the certificate in Table~\ref{tab:certs}, in terms of the standard basis $e_0,\dots,e_{d-1}$ of $\Z^d$, where coordinate $j$ is the coefficient of $\zeta^j$. In every case $w^{(N)}=-w^{(0)}$.

\medskip
\noindent $n=5$ ($\varphi(n)=4$, $N=4$, $w^{(4)}=-w^{(0)}$):\\
\quad $w^{(0)} = e_{0}$;\quad $w^{(1)} = e_{0} + e_{3}$;\quad $w^{(2)} = e_{3}$;\quad $w^{(3)} = -e_{0} + e_{2} + e_{3}$.\par\smallskip
\noindent $n=7$ ($\varphi(n)=6$, $N=3$, $w^{(3)}=-w^{(0)}$):\\
\quad $w^{(0)} = -e_{0} - e_{2}$;\quad $w^{(1)} = -e_{0}$;\quad $w^{(2)} = -e_{0} + e_{3} + e_{4}$.\par\smallskip
\noindent $n=9$ ($\varphi(n)=6$, $N=3$, $w^{(3)}=-w^{(0)}$):\\
\quad $w^{(0)} = -e_{4} - e_{5}$;\quad $w^{(1)} = e_{0} - e_{4}$;\quad $w^{(2)} = e_{0} + e_{5}$.\par\smallskip
\noindent $n=11$ ($\varphi(n)=10$, $N=2$, $w^{(2)}=-w^{(0)}$):\\
\quad $w^{(0)} = -e_{4} - e_{6} - e_{7} + e_{9}$;\quad $w^{(1)} = e_{2} + e_{6} - e_{7} + e_{9}$.\par\smallskip
\noindent $n=13$ ($\varphi(n)=12$, $N=2$, $w^{(2)}=-w^{(0)}$):\\
\quad $w^{(0)} = -e_{0} - e_{3} + e_{6} - e_{11}$;\quad $w^{(1)} = e_{0} - e_{3} + e_{4} - e_{6} - e_{11}$.\par\smallskip
\noindent $n=15$ ($\varphi(n)=8$, $N=3$, $w^{(3)}=-w^{(0)}$):\\
\quad $w^{(0)} = -e_{4} - e_{7}$;\quad $w^{(1)} = e_{0} + e_{5}$;\quad $w^{(2)} = e_{2} - e_{4} + e_{7}$.\par\smallskip
\noindent $n=17$ ($\varphi(n)=16$, $N=2$, $w^{(2)}=-w^{(0)}$):\\
\quad $w^{(0)} = e_{4} - e_{6} - e_{8}$;\quad $w^{(1)} = -e_{4} - e_{9} + e_{11} - e_{13}$.\par\smallskip
\noindent $n=19$ ($\varphi(n)=18$, $N=2$, $w^{(2)}=-w^{(0)}$):\\
\quad $w^{(0)} = e_{0} - e_{4} - e_{11} - e_{12} + e_{16}$;\quad $w^{(1)} = e_{0} - e_{1} + e_{2} + e_{5} - e_{8} + e_{15} - e_{17}$.\par\smallskip
\noindent $n=21$ ($\varphi(n)=12$, $N=2$, $w^{(2)}=-w^{(0)}$):\\
\quad $w^{(0)} = -e_{0} - e_{1} + e_{9}$;\quad $w^{(1)} = -e_{0} + e_{3} - e_{5} - e_{11}$.\par\smallskip
\noindent $n=23$ ($\varphi(n)=22$, $N=2$, $w^{(2)}=-w^{(0)}$):\\
\quad $w^{(0)} = e_{4} + e_{12} - e_{13} + e_{14} - e_{15}$;\quad $w^{(1)} = -e_{4} + e_{12} - e_{13}$.\par\smallskip
\noindent $n=25$ ($\varphi(n)=20$, $N=2$, $w^{(2)}=-w^{(0)}$):\\
\quad $w^{(0)} = -e_{16} + e_{18} - e_{19}$;\quad $w^{(1)} = -e_{1} - e_{3} - e_{6} + e_{8} + e_{9} + e_{13}$.\par\smallskip


\begin{thebibliography}{99}

\bibitem{A+07} W.~Adamczak, K.~Andrew, L.~Bergen, D.~Ethier, P.~Hernberg, J.~Lin and C.~Tamon, \emph{Non-uniform mixing of quantum walk on cycles}, Int.\ J.\ Quantum Inf.\ \textbf{5} (2007), no.~6, 781--793, \DOI{10.1142/S0219749907003195}. arXiv:0708.2096.

\bibitem{ABTW03} A.~Ahmadi, R.~Belk, C.~Tamon and C.~Wendler, \emph{On mixing in continuous-time quantum walks on some circulant graphs}, Quantum Inf.\ Comput.\ \textbf{3} (2003), no.~6, 611--618, \DOI{10.26421/QIC3.6-4}. arXiv:quant-ph/0209106.

\bibitem{ACK26} W.~C.~Aw, X.~Cao and C.~Y.~Ku, \emph{Constrained cyclic roots of prime-power length and uniform mixing}, preprint (2026), arXiv:2612.36095.

\bibitem{CZ26} X.~Cao and C.~Zhu, \emph{Uniform mixing and $\varepsilon$-uniform mixing on cycles}, preprint (2026), arXiv:2607.04207.

\bibitem{dMU21} L.~de~Moura and S.~Ullrich, \emph{The Lean~4 theorem prover and programming language}, in: Automated Deduction -- CADE 28, Lecture Notes in Comput.\ Sci.\ \textbf{12699}, Springer, 2021, 625--635, \DOI{10.1007/978-3-030-79876-5_37}.

\bibitem{FC} Google DeepMind, \emph{Formal Conjectures}, \url{https://github.com/google-deepmind/formal-conjectures}, files \path{FormalConjectures/Arxiv/quant-ph.0209106/CycleMixing.lean} and \path{FormalConjectures/Wikipedia/Schanuel.lean} (accessed December 2026).

\bibitem{GMR17} C.~Godsil, N.~Mullin and A.~Roy, \emph{Uniform mixing and association schemes}, Electron.\ J.\ Combin.\ \textbf{24} (2017), no.~3, Paper No.~3.22, \DOI{10.37236/4745}. arXiv:1301.5889.

\bibitem{GPY26} A.~Gray, P.~Patel and I.~Young, \emph{The cycle $C_9$ does not admit uniform mixing}, preprint (2026), arXiv:2607.28345.

\bibitem{Lan66} S.~Lang, \emph{Introduction to Transcendental Numbers}, Addison-Wesley, Reading, MA, 1966.

\bibitem{Mathlib20} The mathlib Community, \emph{The Lean mathematical library}, in: Proceedings of the 9th ACM SIGPLAN International Conference on Certified Programs and Proofs (CPP 2020), ACM, 2020, 367--381, \DOI{10.1145/3372885.3373824}.

\bibitem{Mon26} H.~Monterde, \emph{Local $\epsilon$-uniform mixing in continuous quantum walks}, preprint (2026), arXiv:2603.20977.

\bibitem{MR02} C.~Moore and A.~Russell, \emph{Quantum walks on the hypercube}, in: Randomization and Approximation Techniques in Computer Science (RANDOM 2002), Lecture Notes in Comput.\ Sci.\ \textbf{2483}, Springer, 2002, 164--178, \DOI{10.1007/3-540-45726-7_14}. arXiv:quant-ph/0104137.

\bibitem{OAI26} OpenAI, \emph{Schanuel's conjecture}, preprint dated December 9, 2026 (repository edition of \mbox{December 11, 2026}), \url{https://github.com/openai/math/blob/0a7d702ba75db81ba09de7600adeefcd637588c1/preprints/Schanuels-conjecture-December-11-2026/paper.pdf}; Lean theorem \path{OAI.NumberTheory.Transcendence.schanuel}.

\bibitem{Sut26} A.~V.~Sutherland, \emph{Schanuel's conjecture: verification status}, online report, December 19, 2026, \url{https://math.mit.edu/~drew/schanuel/}.

\bibitem{TR26} \path{the-omega-institute/trureturing}, Lean repository, pull request \#14443 (proof for $C_{21}$), \url{https://github.com/the-omega-institute/trureturing/pull/14443}.

\bibitem{Ye26} Z.~Ye, \emph{Instantaneous uniform mixing on cycle graphs: unconditional exclusion of even cycles and complete characterization under Schanuel's conjecture}, manuscript and Lean formalization, December 15, 2026, \DOI{10.5281/zenodo.25246709}; \url{https://github.com/LingyeNBird/cycle-quantum-walk-uniform-mixing}.

\end{thebibliography}
\end{document}